\documentclass{amsart}
\usepackage[margin=4cm]{geometry}
\usepackage[T1]{fontenc}
\usepackage[utf8]{inputenc}
\usepackage{amsmath,amssymb,amsthm,mathtools}
\usepackage{enumitem}
\usepackage{dirtytalk}
\usepackage{microtype}
\usepackage{xcolor}
\usepackage{tikz}
\usepackage{hyperref}
\hypersetup{
  colorlinks=true,
  linkcolor=blue,
  citecolor=blue,
  urlcolor=blue
}
\newtheorem{theorem}{Theorem}[section]
\newtheorem{proposition}[theorem]{Proposition}
\newtheorem{lemma}[theorem]{Lemma}

\theoremstyle{definition}
\newtheorem{definition}[theorem]{Definition}
\newtheorem{example}[theorem]{Example}
\newtheorem*{definition*}{Definition}

\theoremstyle{remark}
\newtheorem{remark}[theorem]{Remark}

\newcommand{\Fix}{\operatorname{Fix}}
\newcommand{\Stab}{\operatorname{Stab}}
\newcommand{\Aut}{\operatorname{Aut}}

\newcommand{\N}{\mathbb N}
\newcommand{\h}{\mathfrak h}
\newcommand{\hh}{\widehat{\mathfrak h}}

\newcommand{\Roll}{\overline{X}^{\mathrm R}}
\newcommand{\bdreg}{\partial_{\mathrm{reg}}}
\newcommand{\bdry}{\partial_{\infty}}
\newcommand{\act}{\curvearrowright}
\allowdisplaybreaks

\title[Selflessness for cubulated groups]{Complete selflessness for groups acting on CAT(0) cube complexes}
\author{Tattwamasi Amrutam}
\address{Institute of Mathematics of the Polish Academy of Sciences, ul. Sniadeckich 8, 00-656, Warszawa, Poland}
\email{tattwamasiamrutam@gmail.com}
\thanks{T.A. acknowledges support from the National Science Centre, Poland,
under SONATA grant no.~2025/59/D/ST1/03117.}
\author[Banerjee]{Arka Banerjee}
\address{Department of Mathematics
School of Mathematical Sciences
Ramakrishna Mission Vivekananda Educational \& Research Institute (RKMVERI)
PO Belur Math, Dist Howrah 711202
West Bengal, India}
\email{banerjee20arka@gmail.com}
\author[Gulbrandsen]{Daniel L. Gulbrandsen}
\address{Department of Mathematics, Adams State University, Alamosa, CO 81101}
\email{dangulbrandsen@yahoo.com}
\date{}

\begin{document}
\begin{abstract}
Let $G$ be a countable group acting essentially and non-elementarily
by cubical automorphisms on a finite-dimensional, second countable
CAT(0) cube complex $X$ with no Euclidean factors. We show that for any
finite set of vertices of $X$, there is a finite set of medians of triples of attracting poles of regular elements of $G$ whose cubical convex hull contains the given finite set.

As an application, we show that if $G$ has no nontrivial finite normal
subgroup and some finite set of vertices of $X$ has finite pointwise
stabilizer, then the reduced group $C^*$-algebra $C_r^*(G)$, equipped
with its canonical trace, is completely selfless.

Let $\Delta_1,\ldots,\Delta_p$ be thick locally finite semi-regular
right-angled buildings of finite rank and irreducible non-spherical
type. We deduce that every uniform lattice in
$\prod_{i=1}^p\textrm{Aut}(\Delta_i)$ is completely $C^*$-selfless.
This includes the non-residually finite,
algebraically irreducible uniform lattices constructed by Hughes in
products of two right-angled buildings of pentagonal type.
\end{abstract}

\maketitle

\section{Introduction}\label{sec:selfless-def}\label{sec:known}
\begingroup
\hypersetup{hidelinks}
Robert~\cite{robert2025selfless} introduced the notion of selflessness
for $C^*$-probability spaces. Subsequently, Ozawa
\cite[Section~6]{ozawa2025proximality} introduced a stronger notion,
namely complete selflessness. Given a nontrivial countable group $G$, with $\tau_G$ being the
canonical trace on the reduced group $C^*$-algebra $C_r^*(G)$, we say that $(C_r^*(G),\tau_G)$ is
\emph{selfless} if, for some free ultrafilter $\omega$ on $\N$, the
diagonal embedding of $C_r^*(G)$ into its norm ultrapower
$C_r^*(G)^\omega$ extends to a unital trace-preserving embedding
of the reduced free product $(C_r^*(G),\tau_G)*(C_r^*(G),\tau_G)$
into $(C_r^*(G)^\omega,\tau_G^\omega)$, where we identify $C_r^*(G)$
with the first free factor. If this embedding can be chosen to be
locally liftable by completely positive contractions to
$\ell^\infty(\N,C_r^*(G))$, we say that $(C_r^*(G),\tau_G)$ is
\emph{completely selfless}. In this case, we also say that $G$ is
\emph{completely $C^*$-selfless}.

One of the consequences of selflessness in the tracial setting is
strict comparison~\cite[Theorem~3.1]{robert2025selfless}
(see also~\cite{robert2026strict}). Motivated by the work of Magee-Louder~\cite{LouderMagee2025} (which gives selflessness of $C_r^*(\mathbb F_2)$
(see~\cite[Section~3.4]{amrutam2025strict})), selflessness was established in \cite{amrutam2025strict} for a big class of acylindrically hyperbolic groups with rapid decay. Since then, it has been shown for many other classes of groups. For results on selflessness of
reduced free products, amalgamated free products, HNN extensions
and graph products, see~\cite{HKER2025,KEPT2025,GKEPT2026,flores2026graph}.
The notion of selflessness has also been extended to inclusions
\cite{HKEPR} and $C^*$-correspondences~\cite{GJKEPR2026}. We refer
the reader to Kunnawalkam Elayavalli's survey~\cite{KE2026path}.

For results on linear groups, see
\cite{vigdorovich2026selfless}, Thompson's group $F$
\cite{brucegeffen2026thompson} and free Burnside groups of sufficiently
large odd exponent~\cite{cascioli2026burnside} (also see see~\cite{amrutamklissepagliero2026inner}).

One way of establishing complete selflessness is to use the dynamics
of a group action. For instance, Ozawa~\cite[Theorem~11]{ozawa2025proximality}
showed that every infinite countable group admitting a topologically
free extreme boundary action is completely $C^*$-selfless. For other
applications of boundary dynamics to selflessness, see
\cite{Yang2026,MaWangYang2025BassSerre,MaWangYang2025,rybak2026boundary,LeBarsLeibtagVigdorovich2026}.

In this paper, we are interested in the following question. Suppose
that a countable group $G$ acts by cubical automorphisms on a
finite-dimensional CAT(0) cube complex $X$. Under what conditions
on the action $G\act X$ is $(C_r^*(G),\tau_G)$ completely selfless?

Amrutam, Chen and Wasilewski~\cite[Theorem~1.2]{ACW} showed that for a
nontrivial finitely generated group $G$ with rapid decay,
$(C_r^*(G),\tau_G)$ is selfless if and only if $G$ has trivial amenable
radical. In particular, if $G$ is an infinite finitely generated icc
group acting properly on $X$ by cubical automorphisms with uniformly
bounded stabilizers, then $(C_r^*(G),\tau_G)$ is selfless
\cite[Corollary~6.12(iii)]{ACW}.

In the above result, all the vertex stabilizers are finite. We may
then ask whether one can obtain selflessness even when all the vertex
stabilizers are infinite. As it turns out, under the assumptions
below, it suffices that the pointwise stabilizer of \emph{one} finite
set of vertices be finite. In fact, we obtain complete selflessness.
\begin{theorem}\label{thm:main}
Let $X$ be a finite-dimensional, second countable CAT(0) cube complex
whose irreducible factors are non-Euclidean. Let a countable group $G$
act essentially and non-elementarily on $X$ by cubical automorphisms.
Suppose that $G$ has no nontrivial finite normal subgroup and that there
is a finite set $A\subseteq X^0$ with finite pointwise stabilizer
$\bigcap_{v\in A}G_v$. Then $G$ is completely $C^*$-selfless.
\end{theorem}

We do not assume that $G$ is finitely generated or has rapid decay.
Also, when $X$ is a product, $G$ need not split as a direct product.
For instance, consider the algebraically irreducible, non-residually
finite uniform lattices constructed by Hughes~\cite[Corollary~8.9 and
Example~8.10]{Hughes2026} in products of two right-angled buildings of
pentagonal type. Selflessness for these lattices follows
from~\cite[Corollary~6.12(iii)]{ACW}. Theorem~\ref{thm:main} gives
\emph{complete selflessness} (see Example~\ref{ex:hughes}).

Let us explain the role of $A$ in the proof of Theorem~\ref{thm:main}.
In the proof of~\cite[Lemma~3.3]{kar2016ping}, Kar and Sageev use
properness of the action to conclude that the stabilizer of the
median of three distinct strongly separated ultrafilters is finite.
In our case, the stabilizer of every vertex could be infinite. We would therefore
like to realize the vertices of $A$ as medians of suitable triples
of points in the Roller boundary of $X$. As it turns out, it suffices
that $A$ be contained in the cubical convex hull of finitely many
such medians.

Write $X=X_1\times\cdots\times X_p$ for the irreducible decomposition
of $X$. Let $\mathcal R$ be the set of regular elements with skewering
data as in~\cite{ABGM} (see Definition~\ref{def:regular}). For
$g\in\mathcal R$, we denote by $\xi^\pm(g)$ its attracting and
repelling poles in the Roller boundary of $X$.
Let $Z=\{\xi^+(g):g\in\mathcal R\}$. By Theorem~\ref{thm:cubical-pole-separation},
to verify Ozawa's property $P_{\mathrm{PHP}}$, it suffices to find,
for each finite subset $F\subseteq G$, a point of $Z$ whose
translates by the elements of $F$ are pairwise distinct. To this
end, we will show that the action $G\act Z$ is topologically free.

For $h\in\mathcal R$, let
$Z_h=\{z\in Z:z_k\neq\xi_k^-(h)\text{ for every }k\}$. Then
$h^nz\to\xi^+(h)$ for every $z\in Z_h$. Suppose that $a\in G$ fixes a neighbourhood of $\xi^+(h)$ in $Z$
pointwise. Then for each $z\in Z_h$, we have $h^{-n}ah^nz=z$ for all
sufficiently large $n$. By equivariance of the median, the same holds
for the median of any three points of $Z_h$. If these points are
pairwise distinct in each coordinate, their median is a vertex of $X$
by~\cite[Lemma~2.8]{kar2016ping}. The following
theorem is the key ingredient in the proof of Theorem~\ref{thm:main}
and is of independent interest.
\begin{theorem}\label{thm:main2}
Let $X = X_1 \times \cdots \times X_p$ be a finite-dimensional, second countable $\mathrm{CAT}(0)$ cube complex whose irreducible factors $X_k$ are non-Euclidean. Suppose a countable group $G$ acts essentially and non-elementarily on $X$ by cubical automorphisms, and let $h \in \mathcal{R}$.
\begin{enumerate}
    \item[(1)] For every finite subset $A \subseteq X^0$, there exists a finite subset $M \subseteq X^0$ such that $A$ is contained in the cubical convex hull $K$ of $M$, and every vertex of $M$ is the median of three points in $Z_h$ that are pairwise distinct in each coordinate.

If the pointwise stabilizer $\bigcap_{x\in A}G_x$ is finite, then the
setwise stabilizer $\Stab_G(K)$ is also finite.
    \item[(2)]
Suppose that $G$ has no nontrivial
finite normal subgroup and that there is a finite set $A\subseteq X^0$
such that $\bigcap_{x\in A}G_x$ is finite. Then the action $G\act Z$
is topologically free, that is, $\Fix_Z(a)$ has empty interior for
every $a\in G\setminus\{e\}$.
\end{enumerate}
\end{theorem}
Under the hypotheses of Theorem~\ref{thm:main}, the conjugates
$h^{-n}ah^n$ considered above fix $M$ pointwise for all sufficiently
large $n$ and hence belong to the finite group $\Stab_G(K)$.
This is where we use the assumption on the pointwise stabilizer
of $A$. Once we have property $P_{\mathrm{PHP}}$, complete
selflessness follows from~\cite[Theorem~14]{ozawa2025proximality}.
The conclusion for the lattices of Hughes mentioned above is a
special case of the following application of Theorem~\ref{thm:main}.
\begin{theorem}\label{thm:buildings}
Let $\Delta_1,\ldots,\Delta_p$ be thick locally finite semi-regular
right-angled buildings of finite rank and irreducible non-spherical
type. Then every uniform lattice $\Gamma<\prod_{i=1}^p\Aut(\Delta_i)$
is completely $C^*$-selfless.
\end{theorem}

\subsection*{AI Declaration}
We used Codex (OpenAI) to assist with the typesetting of this paper
in \LaTeX.
\endgroup

\section{A criterion for property \texorpdfstring{$P_{\mathrm{PHP}}$}{P\_PHP}}
\label{sec:abstract-north-south}\label{sec:php}
We first recall Ozawa's definition of property $P_{\mathrm{PHP}}$
(see also \cite[Remark~2.11]{ABGM} for its relation with the finite
ping-pong property $P_{\mathrm{FPP}}$).
\begin{definition}[{\cite[Section~8]{ozawa2025proximality}}]\label{def:php}
A group $\Gamma$ has property $P_{\mathrm{PHP}}$ if for every finite subset
$F\subseteq\Gamma$ and every $\varepsilon>0$ there is $N\in\N$ such that for
every $n\geq N$ there are $t_i\in\Gamma$ and subsets
$C_i\subseteq D_i\subseteq\Gamma$, $1\leq i\leq n$, such that the members of the indexed family
\[
 \bigl\{aC_i\ :\ a\in F,\ 1\leq i\leq n\bigr\}
 \ \cup\
 \bigl\{b\,t_j^{-1}(\Gamma\setminus D_j)\ :\ b\in F,\ 1\leq j\leq n\bigr\}
\]
are mutually disjoint, and
\[
 \sup_{x\in\Gamma}
 \Bigl|\ \bigl\{i\ :\ x\in D_i\bigr\}
 \ \cup\
 \bigl\{j\ :\ x\in t_j^{-1}(\Gamma\setminus C_j)\bigr\}\ \Bigr|
 \ \leq\ \varepsilon\, n^{1/2}.
\]
\end{definition}

Following \cite{ozawa2025proximality,vigdorovich2026selfless,LeBarsLeibtagVigdorovich2026},
we use an action of $\Gamma$ on a set $Y$ to obtain $C_i$ and $D_i$
as inverse images under an orbit map.
\begin{proposition}\label{prop:trapping-php}
Let $\Gamma$ act on a nonempty set $Y$. Suppose that there is an
integer $q\geq1$ such that for every finite subset $F\subseteq\Gamma$
and every $n\geq1$, there are $t_i\in\Gamma$ and subsets
$A_i^\delta\subseteq B_i^\delta\subseteq Y$, $1\leq i\leq n$,
$\delta\in\{+,-\}$, satisfying the following conditions.
\begin{enumerate}[label=\textup{(\arabic*)},leftmargin=*]
\item For every $y\in Y$ and $\delta\in\{+,-\}$, we have
$|\{i:y\in B_i^\delta\}|\leq q$.
\item The sets $aA_i^\delta$, indexed by
$(a,i,\delta)\in F\times\{1,\ldots,n\}\times\{+,-\}$, are pairwise
disjoint.
\item For every $1\leq i\leq n$, we have
$t_i^{-1}(Y\setminus B_i^+)\subseteq A_i^-$ and
$t_i^{-1}(Y\setminus A_i^+)\subseteq B_i^-$.
\end{enumerate}
Then $\Gamma$ has property $P_{\mathrm{PHP}}$ and is completely
$C^*$-selfless.
\end{proposition}

\begin{proof}
Fix a finite subset $F\subseteq\Gamma$ and $\varepsilon>0$. Let
$N=\lceil(2q/\varepsilon)^2\rceil$. For $n\geq N$, choose $t_i$,
$A_i^\pm$ and $B_i^\pm$ as above. Fix $o\in Y$ and let
$C_i=\{g\in\Gamma:go\in A_i^+\}$ and
$D_i=\{g\in\Gamma:go\in B_i^+\}$. Then $C_i\subseteq D_i$.
If $x\in aC_i$, then $xo\in aA_i^+$. If
$x\in b\,t_j^{-1}(\Gamma\setminus D_j)$, then
$xo\in b\,t_j^{-1}(Y\setminus B_j^+)\subseteq bA_j^-$ by \textup{(3)}.
Thus \textup{(2)} gives the required disjointness.
Moreover, if $x\in t_j^{-1}(\Gamma\setminus C_j)$, then
$xo\in t_j^{-1}(Y\setminus A_j^+)\subseteq B_j^-$.
By \textup{(1)}, each of the two index sets in
Definition~\ref{def:php} has cardinality at most $q$. Thus their union
has cardinality at most $2q\leq\varepsilon n^{1/2}$, proving property
$P_{\mathrm{PHP}}$. Apply \cite[Theorem~14]{ozawa2025proximality}.
\end{proof}

\begin{remark}
For transversely contractive actions, we may take $A_i^\pm=B_i^\pm$
and $q=1$ in Proposition~\ref{prop:trapping-php}
(see~\cite[Proposition~6.3]{LeBarsLeibtagVigdorovich2026}).
For the action on the flag space in~\cite[Theorem~4.5]{vigdorovich2026selfless},
the bound in~\textup{(1)} follows from the choice of the flags in
general position (see~\cite[Proposition~3.4]{vigdorovich2026selfless}).
In our case, we take $q$ to be the number of irreducible factors of
$X$ (see the proof of Theorem~\ref{thm:cubical-pole-separation}).
\end{remark}

\section{CAT(0) Cube Complexes}\label{sec:cube complexes}
Let $X$ be a finite-dimensional, second countable CAT(0) cube complex
with vertex set $X^0$ and CAT(0) metric $d$. We do not assume that $X$
is locally finite, i.e., that every vertex belongs to only finitely
many cubes. We refer the reader to~\cite{Caprace_2011} for details.
\begin{definition}
On the edges of a CAT(0) cube complex $X$, consider the equivalence
relation generated by identifying opposite edges of each square.
A \emph{hyperplane} $\hh$ is the union of the midcubes dual to the
edges in an equivalence class.
\end{definition}
Given a hyperplane $\hh$ in $X$, $X\setminus\hh$ consists of two
components whose intersections with $X^0$ are called \emph{halfspaces}.
We denote the halfspaces bounded by $\hh$ by $\h$ and
$\h^*=X^0\setminus\h$. Only finitely many hyperplanes separate two
vertices, since each crosses any edge path joining them.
\begin{definition}
Two distinct hyperplanes in $X$ are \emph{transverse} if they intersect.
Two hyperplanes $\hh_1$ and $\hh_2$ are \emph{strongly separated} if
they are disjoint and no hyperplane is transverse to both.
\textcolor{black}{In this case, we also refer to the halfspaces $\h_1$
and $\h_1^*$ as being strongly separated from $\h_2$ and $\h_2^*$.}
\end{definition}
A nonempty subset $K \subseteq X^0$ is
\emph{cubically convex} if it is an intersection of halfspaces.
The \emph{cubical convex hull} of a nonempty subset $M \subseteq X^0$
is the smallest cubically convex subset containing $M$, namely
\[
    \mathrm{Hull}(M)=\bigcap_{\h\supseteq M} \h.
\]
Equivalently, $\mathrm{Hull}(M)$ consists of all vertices $v\in X^0$
for which there does not exist a hyperplane separating $v$ from $M$.

Given any three points $x_1, x_2, x_3 \in X^0$, their \emph{median}
$m(x_1, x_2, x_3) \in X^0$ is the unique vertex lying in every halfspace
that contains at least two of the $x_i$. Thus, if
$K\subseteq X^0$ is cubically convex and $x_1,x_2\in K$, then
$m(x_1,x_2,x_3)\in K$ for every $x_3\in X^0$. For $g\in\Aut(X)$, we have
$gm(x_1,x_2,x_3)=m(gx_1,gx_2,gx_3)$.
\medskip

By~\cite[Proposition~2.6]{Caprace_2011}, $X$ admits
a canonical decomposition $X=X_1\times\cdots\times X_p$ into irreducible
factors. If $G$ acts on $X$ by cubical automorphisms, it permutes
these factors. We denote by $G^0=\ker(G\to\operatorname{Sym}(p))$ the
finite-index normal subgroup preserving each factor.
\begin{definition}
Let $G$ act on a CAT(0) cube complex $X$ by cubical automorphisms.
\begin{enumerate}[label=\textup{(\roman*)},leftmargin=*]
\item The action is \emph{essential} if for every halfspace $\h$,
$x\in X^0$ and $R>0$, there exists $g\in G$ such that $gx\in\h$ and
$d(gx,\hh)>R$.
\item The action is \emph{non-elementary} if $G$ has
no finite orbit in $X \cup \partial_\infty X$, where $\partial_\infty X$
denotes the visual boundary of $X$.
\end{enumerate}
\end{definition}
If $G\act X$ is essential and non-elementary, then so is the induced
action of $G^0$ on each $X_k$~\cite[Lemma~4.6]{fernos2018random}.

\begin{definition}
An irreducible finite-dimensional CAT(0) cube complex $Y$ is
\emph{Euclidean} if $\Aut(Y)$
stabilizes a positive-dimensional Euclidean flat in $Y$. It is
\emph{$\mathbf R$-like} if it contains an $\Aut(Y)$-invariant geodesic line.
\end{definition}
If $\Aut(Y)$ acts essentially on $Y$, the two conditions are
equivalent by~\cite[Lemma~7.1]{Caprace_2011}.

\medskip

Let $\mathfrak{H}$ denote the set of halfspaces of $X$. An
\emph{ultrafilter} on $X$ is a subset $\omega\subseteq\mathfrak{H}$
such that for every halfspace $\h\in\mathfrak{H}$, precisely one of
$\h$ or $\h^*$ belongs to $\omega$, and whenever $\h_1\in\omega$ and
$\h_1\subseteq\h_2$, we have $\h_2\in\omega$.
We denote by $\Roll$ the space of all ultrafilters on
$X$, endowed with the subspace topology inherited from
$\{0,1\}^{\mathfrak H}$. Then $\Roll$ is compact Hausdorff and the map
$v\mapsto\{\h\in\mathfrak H:v\in\h\}$ identifies $X^0$ with a dense
subset of $\Roll$.
For each $\h\in\mathfrak{H}$, the set
$\mathcal{U}_{\h} = \{\omega \in \Roll : \h\in\omega\}$ is clopen in
$\Roll$ and satisfies $\mathcal{U}_{\h}\cap X^0=\h$. The \emph{Roller
boundary} of $X$ is $\partial_R X=\Roll\setminus X^0$.

The map $X^0\to\Roll$ is an embedding if and only if $X$ is locally
finite. Indeed, if $v$ has finite valence, the halfspaces containing $v$
bounded by the hyperplanes dual to the edges at $v$ isolate $v$. Otherwise, a sequence of distinct
neighbours converges to $v$ in $\Roll$, since each differs from $v$
on just one hyperplane and these hyperplanes are distinct.

The median operation extends continuously to $\Roll$ by defining
$m(\omega_1,\omega_2,\omega_3)$ to be the ultrafilter consisting of all
halfspaces belonging to at least two of $\omega_1,\omega_2,\omega_3$,
and this extension is $\mathrm{Aut}(X)$-equivariant
\cite[Lemma~6.21]{fernos2018random}. Since every halfspace of $X$ is the inverse image of
a halfspace of some $X_k$ under the coordinate projection, we have
$\Roll=\prod_{k=1}^p\overline X_k^{\mathrm R}$ and the median is
computed coordinatewise.
\begin{definition}[{\cite[Definition~4.5]{ABGM}}]
Let $Y$ be an irreducible CAT(0) cube complex. A point
$\xi\in\partial_R Y$ is \emph{regular} if there is a descending chain
$\h_1\supsetneq\h_2\supsetneq\cdots$ of halfspaces of $Y$ such that
$\hh_j$ and $\hh_{j+1}$ are strongly separated for every $j$ and
$\bigcap_{j\geq1}\mathcal U_{\h_j}=\{\xi\}$. We denote by $\bdreg Y$
the set of regular points of $\partial_R Y$.
\end{definition}
Let $\omega^{(1)},\omega^{(2)},\omega^{(3)}\in\prod_{k=1}^p\bdreg X_k$
be pairwise distinct in each coordinate. Applying
\cite[Lemma~2.8]{kar2016ping} to each $X_k$, we obtain
$m(\omega^{(1)},\omega^{(2)},\omega^{(3)})\in X^0$.
We now recall the class of elements of $G$ whose attracting and
repelling poles belong to $\prod_{k=1}^p\bdreg X_k$.
\begin{definition}[{\cite[Definition~4.7]{ABGM}}]\label{def:regular}
Let $G$ act by cubical automorphisms on a CAT(0) cube complex
$X=X_1\times\cdots\times X_p$ with irreducible factors $X_k$.
An element $g\in G$ is \emph{regular with skewering data} if
\begin{enumerate}[label=\textup{(\roman*)},leftmargin=*]
\item $g$ preserves each factor $X_k$, and
\item for each $k$ there are strongly separated halfspaces
$\mathfrak b'_k\subsetneq\mathfrak b_k$ of $X_k$ such that
$g\mathfrak b_k\subseteq\mathfrak b'_k$.
\end{enumerate}
We denote the set of such elements by $\mathcal R$.
\end{definition}
For $g\in\mathcal R$, fix such halfspaces in each factor. By
\cite[Lemma~4.8]{ABGM}, the attracting and repelling poles
$\xi^\pm(g)=(\xi_1^\pm(g),\dots,\xi_p^\pm(g))\in\prod_{k=1}^p\bdreg X_k$
are given by
\[
\bigcap_{r\geq0}\mathcal U_{g^r\mathfrak b_k}=\{\xi_k^+(g)\}
~\text{and}~
\bigcap_{r\geq0}\mathcal U_{g^{-r}\mathfrak b_k^*}=\{\xi_k^-(g)\}.
\]

\section{Proofs of the main theorems}\label{sec:idea}
Let $X=X_1\times\cdots\times X_p$ be the irreducible decomposition of a
finite-dimensional, second countable CAT(0) cube complex, with each $X_k$
non-Euclidean. Let a countable group $G$ act essentially and non-elementarily
on $X$ by cubical automorphisms. As observed in Section~\ref{sec:cube complexes},
the action of $G^0$ on each $X_k$ is essential and non-elementary. In particular, no $X_k$ is
quasi-isometric to a line. Indeed, by \cite[Theorem~6.3]{Caprace_2011},
$X_k$ contains the axis of a contracting isometry. If $X_k$ were
quasi-isometric to a line, this axis would be coarsely dense in $X_k$
and its two endpoints would exhaust $\bdry X_k$, contradicting
non-elementarity.

We will apply Proposition~\ref{prop:trapping-php} to the action of $G$
on $X^0$. To choose the sets $A_i^\pm$ and $B_i^\pm$, we first recall
a few facts concerning the poles of regular elements.
By \cite[Theorem~4.12]{ABGM}, given finite subsets
$T_k\subseteq\bdreg X_k$, $1\leq k\leq p$, there is $g\in\mathcal R$
such that $\xi_k^\pm(g)\notin T_k$ for every $k$.

Fix $g\in\mathcal R$ with skewering data
$(\mathfrak b'_k,\mathfrak b_k)_{k=1}^p$. Fix $k$ and suppose that
$U$ is an open neighbourhood of $\xi_k^+(g)$ such that
$\mathcal U_{g^r\mathfrak b_k}\not\subseteq U$ for every $r\geq0$.
Then the sets $\mathcal U_{g^r\mathfrak b_k}\setminus U$ are nonempty,
compact and nested. On the other hand,
\[
\bigcap_{r\geq0}(\mathcal U_{g^r\mathfrak b_k}\setminus U)
=\{\xi_k^+(g)\}\setminus U=\varnothing,
\]
contrary to compactness. Apply the same argument to
$\mathcal U_{g^{-r}\mathfrak b_k^*}$ at $\xi_k^-(g)$. Thus the two
chains form neighbourhood bases at $\xi_k^+(g)$ and $\xi_k^-(g)$,
respectively.
Given open neighbourhoods $U_k^\pm$ of $\xi_k^\pm(g)$, choose
$N_k\geq1$ such that $\mathcal U_{g^{N_k}\mathfrak b_k}\subseteq U_k^+$
and $\mathcal U_{g^{-N_k}\mathfrak b_k^*}\subseteq U_k^-$. Let
$N=\max\{N_1,\ldots,N_p\}$. Since the two chains are decreasing, we have
$\mathcal U_{g^N\mathfrak b_k}\subseteq U_k^+$ and
$\mathcal U_{g^{-N}\mathfrak b_k^*}\subseteq U_k^-$ for every $k$.
For $m\geq2N$, we have
\[
g^m(\overline X_k^{\mathrm R}\setminus U_k^-)
\subseteq\mathcal U_{g^{m-N}\mathfrak b_k}
\subseteq\mathcal U_{g^N\mathfrak b_k}\subseteq U_k^+.
\]
In particular, $g^mz\to\xi^+(g)$ for every $z\in\Roll$ satisfying
$z_k\neq\xi_k^-(g)$ for every $k$. Since the same inclusion gives
$g^{-m}(\overline X_k^{\mathrm R}\setminus U_k^+)\subseteq U_k^-$,
we have $g^{\pm m}x\to\xi^\pm(g)$ for every $x\in X^0$. Thus the poles
do not depend on the choice of skewering data. For $a\in G$, the
images of these halfspaces under $a$ give skewering data for
$aga^{-1}$ in the permuted factors, and
$\xi^\pm(aga^{-1})=a\xi^\pm(g)$.

\begin{lemma}\label{lem:cubical-pole-pairs}
Let $s\in\mathcal R$ and let $V$ be a neighbourhood of $\xi^+(s)$ in
$\Roll$. For every $n\geq1$ there are $g_1,\ldots,g_n\in\mathcal R$
with $\xi^\pm(g_i)\in V$ such that, for each $k$, the $2n$ points
$\xi_k^\pm(g_i)$ are pairwise distinct.
\end{lemma}

\begin{proof}
For $i=1,\ldots,n$, apply \cite[Theorem~4.12]{ABGM} successively to
choose $r_i\in\mathcal R$ such that
\[
\xi_k^\pm(r_i)\notin\{\xi_k^-(s)\}
\cup\{\xi_k^\delta(r_j):j<i,~\delta\in\{+,-\}\}
~(1\leq k\leq p).
\]
Then $s^m\xi^\pm(r_i)\to\xi^+(s)$ for every $i$. Choose $m$ such that
$s^m\xi^\pm(r_i)\in V$ for every $i$ and let $g_i=s^mr_is^{-m}$.
Since $\xi^\pm(g_i)=s^m\xi^\pm(r_i)$ and $s$ preserves every factor,
the poles remain pairwise distinct in each coordinate.
\end{proof}
We now use Lemma~\ref{lem:cubical-pole-pairs} to give a sufficient
condition for applying Proposition~\ref{prop:trapping-php} to the
action of $G$ on $X^0$. Notice that in the following theorem we only
require the translates of $\xi^+(s)$ by the elements of $F$ to be
pairwise distinct as points of $Z$. Lemma~\ref{lem:cubical-pole-pairs}
allows us to choose the poles $\xi^\pm(g_i)$ to be pairwise distinct
in each coordinate.
\begin{theorem}\label{thm:cubical-pole-separation}
Let $G\curvearrowright X$ be as above. Suppose that for every finite $F\subseteq G$
there is $s\in\mathcal R$ such that the tuples $a\xi^+(s)$, $a\in F$, are pairwise
distinct. Then $G$ has property $P_{\mathrm{PHP}}$ and is completely $C^*$-selfless.
\end{theorem}

\begin{proof}
Fix a finite subset $F\subseteq G$ and $n\geq1$. We may assume that
$e\in F$. Choose $s$ as in the hypothesis and pairwise disjoint open
neighbourhoods $W_a$ of $a\xi^+(s)$, $a\in F$, in $\Roll$. Choose an
open product neighbourhood
$V=\prod_k V_k$ of $\xi^+(s)$ contained in $\bigcap_{a\in F}a^{-1}W_a$.
Apply Lemma~\ref{lem:cubical-pole-pairs} to $s$ and $V$ to obtain
$g_1,\ldots,g_n$. For each $k$, the $2n$ poles $\xi_k^\pm(g_i)$ are
distinct and belong to $V_k$. Choose open neighbourhoods
$W_{i,k}^\delta$ of $\xi_k^\delta(g_i)$ such that
$W_{i,k}^\delta\subseteq V_k$ and
$W_{i,k}^\delta\cap W_{j,k}^\eta=\varnothing$ whenever
$(i,\delta)\neq(j,\eta)$. For each $i$ and $\delta\in\{+,-\}$,
choose a halfspace $\mathfrak h_{i,k}^\delta$ from the corresponding
skewering chain such that
$\xi_k^\delta(g_i)\in\mathcal U_{\mathfrak h_{i,k}^\delta}
\subseteq W_{i,k}^\delta$. Since
$\mathcal U_{\mathfrak h_{i,k}^\delta}\cap X_k^0=\mathfrak h_{i,k}^\delta$,
the $2n$ halfspaces $\mathfrak h_{i,k}^\delta$ are pairwise disjoint
for each $k$.

For $1\leq i\leq n$ and $\delta\in\{+,-\}$, let
\[
A_i^\delta=\prod_{k=1}^p\mathfrak h_{i,k}^\delta
~\text{and}~
B_i^\delta=\{x\in X^0:x_k\in\mathfrak h_{i,k}^\delta
\text{ for some }k\}.
\]
Then $A_i^\delta\subseteq B_i^\delta$. For each $x\in X^0$ and each $k$,
there is at most one $i$ such that $x_k\in\mathfrak h_{i,k}^\delta$.
Thus $|\{i:x\in B_i^\delta\}|\leq p$. The sets $A_i^\delta$ are pairwise
disjoint and $aA_i^\delta\subseteq aV\subseteq W_a$ for every $a\in F$.
Consequently, the sets $aA_i^\delta$ are pairwise disjoint as
$(a,i,\delta)$ varies.

For each $i$, choose a sufficiently large positive power $t_i$ of $g_i$
such that $t_i(X_k^0\setminus\mathfrak h_{i,k}^-)\subseteq
\mathfrak h_{i,k}^+$ for every $k$. If $x\in X^0\setminus B_i^+$, then
$(t_i^{-1}x)_k\in\mathfrak h_{i,k}^-$ for every $k$. If
$x\in X^0\setminus A_i^+$, this holds for some $k$. Hence
$t_i^{-1}(X^0\setminus B_i^+)\subseteq A_i^-$ and
$t_i^{-1}(X^0\setminus A_i^+)\subseteq B_i^-$.
Apply Proposition~\ref{prop:trapping-php} with $q=p$.
\end{proof}
To verify the hypothesis of Theorem~\ref{thm:cubical-pole-separation},
we will show that under the assumptions of Theorem~\ref{thm:main},
the action $G\act Z$ is topologically free. We first use
Lemma~\ref{lem:cubical-pole-pairs} to obtain the medians in
Theorem~\ref{thm:main2}(1).
\begin{proof}
[Proof of Theorem~\ref{thm:main2}(1)]
Let $h\in\mathcal R$. Recall that $Z=\{\xi^+(g):g\in\mathcal R\}$ is
a nonempty $G$-invariant subset of $\Roll$ and that
$Z_h=\{z\in Z:z_k\neq\xi_k^-(h)\text{ for every }k\}$.
We first observe that every nonempty relatively open subset $O$
of $Z$ contains three points of $Z_h$ which are pairwise distinct in
each coordinate. Indeed, choose $\xi^+(s)\in O$ and a
neighbourhood $V$ of $\xi^+(s)$ in $\Roll$ such that $V\cap Z\subseteq O$.
Apply Lemma~\ref{lem:cubical-pole-pairs} with $n=p+3$. For each $k$,
at most one of the $p+3$ attracting tuples has $k$-th coordinate
$\xi_k^-(h)$. Thus at least three of these tuples belong to $O\cap Z_h$.
In particular, $Z_h$ is dense in $Z$.

We claim that every halfspace of $X$ contains the median of three
points of $Z_h$ which are pairwise distinct in each coordinate.
Choose three points of $Z_h$ which are pairwise distinct in each
coordinate. By \cite[Lemma~2.8]{kar2016ping}, their coordinatewise
median $v$ belongs to $X^0$. Let $\h$ be a halfspace of $X$. By
essentiality, choose $g\in G$ such that $gv\in\h$. Since $Z$ is
$G$-invariant and the median is $G$-equivariant, $gv$ is the median of
three points of $Z$. At least two of these points belong to
$\mathcal U_{\h}$. Thus $\mathcal U_{\h}\cap Z$ is a nonempty relatively
open subset of $Z$. By the preceding observation, it contains three
points of $Z_h$ which are pairwise distinct in each coordinate.
Their median is a vertex in $\h$.

Fix one such median $v_0$. For each hyperplane separating $v_0$ from
some $x\in A$, choose one such median in the halfspace containing $x$.
There are only finitely many such hyperplanes since $A$ is finite and
any two vertices are separated by finitely many hyperplanes. Let $M$
consist of $v_0$ and the chosen medians, and let $K$ be its cubical
convex hull. If a halfspace $\h$ contains $M$ and omits some $x\in A$,
then $\hh$ separates $v_0$ from $x$. The median chosen in $\h^*$
belongs to $M$, a contradiction. Thus $A\subseteq K$.

Let $\mathcal W$ be the finite set of hyperplanes separating two
vertices of $M$. Every hyperplane separating two vertices of $K$
belongs to $\mathcal W$, since every halfspace containing $M$ contains
$K$. Thus the orientations of the hyperplanes in $\mathcal W$
distinguish the vertices of $K$, and $|K|\leq2^{|\mathcal W|}$.
Suppose that $\bigcap_{x\in A}G_x$ is finite. Since $A\subseteq K$,
the kernel of the restriction homomorphism
$\Stab_G(K)\to\operatorname{Sym}(K)$ is contained in
$\bigcap_{x\in A}G_x$. Thus
\[
|\Stab_G(K)|\leq |K|!\,\Bigl|\bigcap_{x\in A}G_x\Bigr|<\infty. \qedhere
\]
\end{proof}
We now use the finiteness of $\Stab_G(K)$ to prove topological
freeness.
\begin{proof}[Proof of Theorem~\ref{thm:main2}(2)]
Suppose towards a contradiction that $a \in G \setminus \{e\}$ and that $U$ is a nonempty relatively open subset of $Z$ fixed pointwise by $a$. Choose $h \in \mathcal{R}$ with $\xi^+(h) \in U$. For every $z \in Z_h$, we have $h^m z \to \xi^+(h)$ as $m \to \infty$. Thus $h^m z \in U$ and consequently $(h^{-m}ah^m)z = z$ for all sufficiently large $m$.

Let $M \subseteq X^0$ and $K = \operatorname{Hull}(M)$ be as in Theorem~\ref{thm:main2}(1) applied to $h$ and $A$. For each vertex in $M$, fix a triple of points of $Z_h$ whose median is that vertex. Since there are only finitely many such triples, $h^{-m}ah^m$ fixes them pointwise for all sufficiently large $m$. By equivariance of the median, $h^{-m}ah^m$ fixes $M$ pointwise and hence belongs to $\Stab_G(K)$.

Every element of $\ker(G \act Z)$ also fixes $M$ pointwise, so $\ker(G \act Z)$ is a normal subgroup of $G$ contained in $\Stab_G(K)$. Since $\Stab_G(K)$ is finite by Theorem~\ref{thm:main2}(1) and $G$ has no nontrivial finite normal subgroup, we have $\ker(G \act Z) = \{e\}$.

Since $\Stab_G(K)$ is finite, we may pass to a subsequence $(m_j)_{j \geq 1}$ such that $h^{-m_j}ah^{m_j} = b$ for some $b \in \Stab_G(K)$ and every $j$. Fix $z \in Z_h$. For all sufficiently large $j$, we have
\[
bz = (h^{-m_j}ah^{m_j})z = z.
\]
Since $Z_h$ is dense in $Z$ and $\operatorname{Fix}_Z(b)$ is closed, it follows that $b \in \ker(G \act Z) = \{e\}$. Thus $a = e$, a contradiction.
\end{proof}
It remains to verify the hypothesis of Theorem~\ref{thm:cubical-pole-separation}.
\begin{proof}[Proof of Theorem~\ref{thm:main}]
Let $F\subseteq G$ be finite. Since $\Fix_Z(a)$ is closed with empty
interior for every $a\neq e$ by Theorem~\ref{thm:main2}(2), the set
$Z\setminus\bigcup_{a\in F^{-1}F\setminus\{e\}}\Fix_Z(a)$ is a finite
intersection of dense open subsets of $Z$. Choose $s\in\mathcal R$ with
$\xi^+(s)$ in this intersection. If $a,b\in F$ and
$a\xi^+(s)=b\xi^+(s)$, then $b^{-1}a$ fixes $\xi^+(s)$, so $a=b$.
Apply Theorem~\ref{thm:cubical-pole-separation}.
\end{proof}
The following example shows that the assumption in
Theorem~\ref{thm:main} that some finite set of vertices has finite
pointwise stabilizer cannot be removed in general.
\begin{example}\label{ex:leboudec}
Consider Le Boudec's group $G=G(\operatorname{Alt}(3),\operatorname{Sym}(3))$
acting on the $3$-regular tree $T$. Since $\operatorname{Alt}(3)$ acts
freely and transitively on $\{1,2,3\}$ and the point stabilizers in
$\operatorname{Sym}(3)$ have order two, it follows
from~\cite[Theorem~C]{LeBoudec2017} that $G$ is countable, has trivial
amenable radical and is not $C^*$-simple. In particular, $G$ has no
nontrivial finite normal subgroup.

The action of $G$ on $T$ is faithful and transitive on vertices.
Moreover, $G$ contains two hyperbolic elements with disjoint pairs
of fixed points in $\partial_\infty T$ (see~\cite[Section~5]{LeBoudec2017}).
Each half-tree contains vertices arbitrarily far from its bounding
edge. Thus the action is essential. Also, every orbit in $T$ is
unbounded since the orbit of a vertex is unbounded. A finite orbit in
$\partial_\infty T$ would be fixed pointwise by a positive power of
each of the two hyperbolic elements, a contradiction. Thus the action
is non-elementary. Also, $T$ is irreducible and non-Euclidean,
since it is a tree and no geodesic line is invariant under the
vertex-transitive action of $\Aut(T)$.

Let $A$ be a finite set of vertices of $T$ and choose a ball
containing $A$. Consider a geodesic ray starting at the centre of
this ball. At each vertex of the ray outside the ball, the edge
which does not belong to the ray determines a half-tree disjoint
from the ray. These half-trees are pairwise disjoint and do not
intersect $A$. By the proof of~\cite[Theorem~C]{LeBoudec2017}, for
each such half-tree there is a nontrivial element of $G$ fixing the
complementary half-tree (which contains $A$) pointwise. Since these elements have pairwise
disjoint supports, they are distinct. Thus $\bigcap_{v\in A}G_v$
is infinite.

Finally, since $C_r^*(G)$ is not simple, $(C_r^*(G),\tau_G)$ is
not even selfless by~\cite[Theorem~3.1]{robert2025selfless}.
\end{example}
To prove Theorem~\ref{thm:buildings}, we apply Theorem~\ref{thm:main}
to the action of $\Gamma$ on the product of the Davis realizations
of the buildings $\Delta_i$.
\begin{proof}[Proof of Theorem~\ref{thm:buildings}]
For each $1\leq i\leq p$, let $(W_i,S_i)$ be the Coxeter system of
$\Delta_i$ and let $X_i$ be its Davis realization. Let
$X=\prod_{i=1}^p X_i$. Since the buildings are locally finite and of
finite rank, $X$ is a locally finite, finite-dimensional CAT(0) cube
complex. In particular, $X$ is proper and second countable.
By~\cite[Theorem~1.1]{Caprace2014}, $\Aut(\Delta_i)$ acts transitively
on the chambers of $\Delta_i$. Since chamber stabilizers are compact
and $\Gamma$ is a uniform lattice, $\Gamma$ acts properly and
cocompactly on $X$ by cubical automorphisms. In particular, $\Gamma$
is countable and finitely generated, and the vertex stabilizers are
uniformly bounded.

We first observe that every finite-index subgroup of $\Gamma$ has
trivial centre. Indeed, each such subgroup has finitely many orbits
of chambers in $\prod_{i=1}^p\Delta_i$. Since this building is thick
and every irreducible factor of its Weyl group is infinite, the
assertion follows from~\cite[Corollary~3.5]{AbramenkoBrown2009}.
If $\gamma\in\Gamma$ has finite conjugacy class, then its centralizer
has finite index in $\Gamma$. Since $\gamma$ belongs to the centre
of its centralizer, $\gamma=e$. Thus $\Gamma$ is icc and, in
particular, has no nontrivial finite normal subgroup.

Suppose that $\Gamma$ has a finite orbit in $\partial_\infty X$.
The stabilizer of a point in this orbit has finite index in $\Gamma$
and hence acts properly and cocompactly on $X$. By
\cite[Lemma~2.4]{Hosaka2012}, its centre is infinite, a contradiction.
Also, $\Gamma$ has no finite orbit in $X$, since its orbits are
coarsely dense and $X$ is unbounded. Hence the action is non-elementary.

We now show that the action is essential. Fix $v\in X^0$ and let
$\hh$ be a hyperplane of $X$. It is the inverse image of a hyperplane
of some $X_i$ under the coordinate projection. In $X_i$, we can
choose an edge dual to this hyperplane joining the centre of a
chamber to the centre of a panel of type $s\in S_i$. Indeed, every
edge of a chamber is parallel in a cube of that chamber to an edge
issuing from its centre.

Since $(W_i,S_i)$ is non-spherical, $|S_i|\geq2$. By irreducibility,
there exists $t\in S_i$ such that $st\neq ts$. Indeed, otherwise
$W_i=\langle s\rangle\times\langle S_i\setminus\{s\}\rangle$,
contradicting irreducibility. Consider the $\{s,t\}$-residue of the
given chamber. Since $s$ and $t$ generate the infinite dihedral group,
the Davis realization of this residue is the barycentric subdivision
of a biregular tree. It is a convex subcomplex of $X_i$
by~\cite[Lemma~4.14 and Proposition~4.19]{Haglund2006}. By thickness,
the tree has no vertices of valence one. Thus the chosen edge lies
on a geodesic line in this tree and hence in $X_i$. Keeping the other
coordinates fixed, we obtain a geodesic line in $X$ perpendicular
to $\hh$.

Let $c$ be either of the two unit-speed rays on this line starting
at its intersection with $\hh$. Initially
$d_{\mathrm{CAT}(0)}(c(t),\hh)=t$. Convexity of distance to $\hh$ and
the inequality $d_{\mathrm{CAT}(0)}(c(t),\hh)\leq t$ give equality for
every $t\geq0$.
If $\Gamma v$ is $R$-dense, for $t>R$ choose $\gamma\in\Gamma$ with
$d_{\mathrm{CAT}(0)}(\gamma v,c(t))\leq R<t=d_{\mathrm{CAT}(0)}(c(t),\hh)$.
Thus $\gamma v$ and $c(t)$ lie on the same side of $\hh$, and
\begin{align*}
d_{\mathrm{CAT}(0)}(\gamma v,\hh)
&\geq d_{\mathrm{CAT}(0)}(c(t),\hh)-d_{\mathrm{CAT}(0)}(\gamma v,c(t))\\
&\geq t-R.
\end{align*}
Apply this on both sides of $\hh$. Thus the action is essential.

Finally, the link of the centre of a chamber in $X_i$ is the nerve
of $(W_i,S_i)$~\cite[Lemma~4.18]{Haglund2006}. Since $(W_i,S_i)$
is right-angled and irreducible, this nerve is not a nontrivial
join. Since the link of a vertex in a nontrivial cubical product
is a join, $X_i$ is irreducible. Moreover, the action of $\Gamma$
on each $X_i$ is essential by the preceding argument. If $X_i$ were
Euclidean, then by~\cite[Lemma~7.1]{Caprace_2011} there would be an
$\Aut(X_i)$-invariant geodesic line in $X_i$. Its two endpoints
would give a finite $\Gamma$-orbit in $\partial_\infty X$,
a contradiction. Apply Theorem~\ref{thm:main}.
\end{proof}
We now give a concrete example to which Theorem~\ref{thm:buildings}
applies.
\begin{example}\label{ex:hughes}
Let $\Delta_1$ and $\Delta_2$ be thick locally finite semi-regular
right-angled buildings whose Coxeter defining graphs are pentagons.
For $i=1,2$, let $X_i$ be the Davis realization of $\Delta_i$.
The thickness parameters may vary with the panel type. If $q_{i,s}$
denotes the thickness of a panel of type $s$ in $\Delta_i$, the
vertex links in $X_i$ are $C_5$, $K_{q_{i,s},2}$ and
$K_{q_{i,s},q_{i,t}}$, where $s$ and $t$ are adjacent types in the
last case~\cite[Lemmas~4.17 and~4.18]{Haglund2006}. These links have
no vertices of valence one, so every direction extends to a link
geodesic of length $\pi$. Thus in this case $X_i$ is geodesically
complete.

To obtain the examples of Hughes, for $i=1,2$ take the thickness
parameters of $\Delta_i$, in cyclic order, to be
$(q_i,r_i,q_i,s_i,s_i)$, where $q_1,q_2$ are sufficiently large even
integers and $r_i,s_i\geq3$ are arbitrary integers. The reflection
fixing the second type interchanges the first and third types and
the fourth and fifth types. Thus it exchanges two nonadjacent types
of thickness $q_i$ and preserves the thickness parameters. This
verifies the symmetry assumptions in~\cite[Definition~8.2 and
Theorem~8.4]{Hughes2026}. By~\cite[Corollary~8.9 and
Example~8.10]{Hughes2026}, there are algebraically irreducible,
non-residually finite uniform lattices in
$\Aut(\Delta_1)\times\Aut(\Delta_2)$. By Theorem~\ref{thm:buildings}, every such lattice is completely $C^*$-selfless.
\end{example}
\bibliographystyle{amsalpha}
\bibliography{selfless}
\end{document}